\documentclass[11pt]{amsart}
\usepackage[letterpaper,textwidth=6.50in,textheight=9.50in,centering]{geometry}
\usepackage{amsmath,amssymb,amsthm}
\usepackage[hidelinks]{hyperref}
\hypersetup{
  pdftitle={Jacobson ascent for Ore extensions},
  pdfauthor={Jakob Cimpri\v{c}},
  pdfkeywords={Jacobson ring, Ore extension, skew polynomial ring, one-sided Noetherian ring}
}
\newtheorem{main}{Theorem}

\newtheorem{lemma}{Lemma}[section]
\newtheorem{corollary}[lemma]{Corollary}
\theoremstyle{definition}
\newtheorem{definition}[lemma]{Definition}
\theoremstyle{remark}
\newtheorem{remark}[lemma]{Remark}
\DeclareMathOperator{\Jac}{Jac}
\DeclareMathOperator{\rk}{rk}
\DeclareMathOperator{\ann}{ann}
\newcommand{\Fam}{\mathcal P}
\newcommand{\Z}{\mathbb Z}
\newcommand{\op}{\mathrm{op}}
\title{Jacobson ascent for Ore extensions}
\author{Jakob Cimpri\v{c}}
\address{University of Ljubljana, Faculty of Mathematics and Physics,
Department of Mathematics,\newline \mbox{Jadranska 21}, SI-1000 Ljubljana, Slovenia}
\address{Institute of Mathematics, Physics and Mechanics,
Department of Mathematics,\newline \mbox{Jadranska 19}, SI-1000 Ljubljana, Slovenia}
\email{jaka.cimpric@fmf.uni-lj.si}
\thanks{The author acknowledges financial support from the Slovenian
Research and Innovation Agency (ARIS) through research programme
P1-0222 (\emph{Algebra, operator theory and financial mathematics})
and research project J1-60011 (\emph{The truncated moment problem
via real algebraic geometry}).}
\date{}
\begin{document}
\begin{abstract}
We prove that if a ring \(R\) is Jacobson and left Noetherian, then its Ore extension
\(R[x;\sigma,\delta]\) is Jacobson for every unital endomorphism
\(\sigma\) of \(R\) and every \(\sigma\)-derivation \(\delta\).
If \(\sigma\) is an automorphism, right Noetherianity also suffices.
For injective endomorphisms, however, the choice of side matters.
We construct a Jacobson right principal ideal domain \(R\) and an
injective endomorphism \(\sigma\) of \(R\) for which \(R[x;\sigma]\)
is not Jacobson. These results answer a question of Goodearl and
Letzter affirmatively and a question of Nasr-Isfahani and Moussavi
negatively.
\end{abstract}
\maketitle

\section{Introduction}

A ring is \emph{Jacobson} if every prime factor has zero Jacobson
radical. Given an extension \(R\subseteq S\) with \(R\) Jacobson, we ask
whether \(S\) is Jacobson too. We call this the question of
\emph{Jacobson ascent}. For \(S=R[x]\) the answer is always yes, by
Krull \cite{Krull} and Goldman \cite{Goldman} in the commutative case
and Watters \cite{Watters} in general. For Ore extensions even the
choice between left and right Noetherian coefficients can change
the answer.

All rings and endomorphisms are unital. Ideals are two-sided unless
specified otherwise. Let \(\sigma\) be an endomorphism of \(R\) and
let \(\delta\) be a \(\sigma\)-derivation, that is, an additive map
satisfying \(\delta(rs)=\sigma(r)\delta(s)+\delta(r)s\).
We write coefficients on the left, so
\[
  S=R[x;\sigma,\delta]=\bigoplus_{i\ge0}Rx^i,\qquad
  xr=\sigma(r)x+\delta(r)\quad(r\in R).
\]
We write \(R[x;\sigma]\) when \(\delta=0\).

\subsection*{Two questions}
Assume throughout the introduction that \(R\) is Jacobson.

\emph{The mixed case.}
For right Noetherian \(R\), Goldie and Michler
\cite[Theorem~1.11, p.~342]{GM} proved ascent when \(\sigma\) is an
automorphism and \(\delta=0\). Jordan \cite[Theorem~3.5, p.~288]{Jordan}
proved it when \(\sigma=\mathrm{id}\) and \(\delta\) is any derivation.
Goodearl and Letzter \cite[\S1, p.~1673]{GL95} raised the question whether ascent
holds for Noetherian \(R\) when \(\sigma\) is an automorphism and
\(\delta\) is any \(\sigma\)-derivation. They proved it for commutative
\(R\) \cite[Theorem~4.3, p.~1678]{GL95}.

\emph{The choice of side.}
Irving \cite[Theorem~7.3, p.~329]{Irving} proved ascent to
\(R[x;\sigma]\) for commutative Noetherian \(R\) and arbitrary \(\sigma\).
Nasr-Isfahani and Moussavi \cite[Theorem~2.13]{NM} proved ascent to
\(R[x;\sigma]\) over left Noetherian \(R\) with injective \(\sigma\),
and asked whether
right Noetherianity suffices \cite[pp.~235 and~245]{NM}.

We answer the first question affirmatively and the second negatively.
Remark~\ref{rem:reduction} shows how to remove the injectivity assumption
from the result of Nasr-Isfahani and Moussavi when \(\delta=0\).

\begin{main}\label{ore:main}
If \(R\) is left Noetherian and Jacobson, then \(R[x;\sigma,\delta]\)
is Jacobson for every unital endomorphism \(\sigma\) of \(R\) and every
\(\sigma\)-derivation \(\delta\).
\end{main}

For automorphisms we can move coefficients past \(x\) in both
directions. This gives the following answer to Goodearl and Letzter.

\begin{corollary}\label{ore:auto}
If \(R\) is a left or right Noetherian Jacobson ring and \(\sigma\)
is an automorphism, then \(R[x;\sigma,\delta]\) is Jacobson for every
\(\sigma\)-derivation \(\delta\).
\end{corollary}
\begin{proof}
Theorem~\ref{ore:main} covers the left Noetherian case. If \(R\)
is right Noetherian, use \(rx=x\sigma^{-1}(r)-\delta(\sigma^{-1}(r))\)
to write
\[
 S^{\op}\cong R^{\op}[x;\sigma^{-1},-\delta\circ\sigma^{-1}].
\]
Now \(R^{\op}\) is left Noetherian and Jacobson. Apply
Theorem~\ref{ore:main} and use invariance of the Jacobson property
under passage to opposite rings.
\end{proof}

The skew Hilbert basis theorem \cite[Theorem~1.2.9(iv)]{MR} gives
Noetherianity of \(S\) on the same side as \(R\) in the corollary,
so the result can be iterated. The chain condition on \(R\) cannot
simply be omitted. Pearson and Stephenson \cite{PS} gave a commutative
non-Noetherian Jacobson ring and an automorphism for which ascent fails
even with \(\delta=0\).

For an injective endomorphism the passage to opposite rings can fail.
The next result answers the question of Nasr-Isfahani and Moussavi.

\begin{main}\label{thm:B}
There exist a Jacobson right principal ideal domain \(R\) and an
injective endomorphism \(\sigma\) of \(R\) such that \(R[x;\sigma]\)
is not Jacobson.
\end{main}

In fact, a prime factor of \(R[x;\sigma]\) has a nonzero locally
nilpotent ideal, so its Levitzki radical is nonzero. We summarize
when the indicated hypotheses guarantee Jacobson ascent.

\smallskip
\begin{center}
\begingroup
\small
\renewcommand{\arraystretch}{1.2}
\setlength{\tabcolsep}{3pt}
\begin{tabular*}{\linewidth}{@{\extracolsep{\fill}}llcc@{}}
\hline
\(\sigma\) & \(\delta\) & \(R\) left Noetherian & \(R\) right Noetherian\\
\hline
Automorphism & \(0\) & Yes, via \(R^{\op}\) & Yes, Goldie--Michler \cite{GM}\\
Identity & Arbitrary & Yes, via \(R^{\op}\) & Yes, Jordan \cite{Jordan}\\
Automorphism & Arbitrary & \multicolumn{2}{c@{}}{Yes, Corollary~\ref{ore:auto}}\\[-2pt]
 & & \multicolumn{2}{c@{}}{\footnotesize For commutative \(R\), Goodearl--Letzter \cite{GL95}}\\
\hline
Arbitrary & \(0\) & Yes, Nasr-Isfahani--Moussavi \cite{NM} and Remark~\ref{rem:reduction} & Can fail, Theorem~\ref{thm:B}\\[-2pt]
 & & \multicolumn{2}{c@{}}{\footnotesize For commutative \(R\), Irving \cite{Irving}}\\
Arbitrary & Arbitrary & Yes, Theorem~\ref{ore:main} & Can fail, Theorem~\ref{thm:B}\\
\hline
\end{tabular*}
\endgroup
\end{center}
\smallskip

\medskip
\noindent\textbf{Organization of the paper.}
Sections~\ref{sec:lower}--\ref{sec:a-conclusion} prove Theorem~\ref{ore:main}.
Sections~\ref{sec:example}--\ref{sec:b-conclusion} prove Theorem~\ref{thm:B}.
The two proofs can be read independently.

\section{Constructing the first prime}\label{sec:lower}

Throughout Sections~\ref{sec:lower}--\ref{sec:a-conclusion}, let \(R\)
be left Noetherian and Jacobson, and put \(S=R[x;\sigma,\delta]\)
as in Theorem~\ref{ore:main}. Suppose, towards a contradiction, that
\(\Jac(S/P)\ne 0\) for a prime \(P\) of \(S\). Set
\[
 B=S/P,\qquad J=\Jac(B),\qquad X=x+P,\qquad A=R/(P\cap R).
\]
We write \(\bar f=f+P\) and identify \(A\) with the image of \(R\)
in \(B\). Thus \(A\) is left Noetherian and Jacobson. We do not
assume that \(\sigma\) or \(\delta\) induces a map on \(A\).
On any right \(B\)-module we write \(vr=v\bar r\) for \(r\in R\).
Products of additive subgroups denote sums of products.

\smallskip
\noindent\textbf{Plan.}
In \(B\) the powers of \(X\) may satisfy relations over \(A\), so we
cannot compare coefficients. We therefore use modules \(F_Q\) in which
this is possible. We seek a prime \(Q\) with \(P\subseteq QS\) for which \(F_Q\) embeds in a
product of copies of \(B\) as a right \(B\)-module. We call such primes \emph{admissible}.
Lemma~\ref{ore:compare} produces admissible
primes from any submodule of such a product on which multiplication by
\(X\) raises degree by one. In \(B\) itself this holds only in high degrees.
The rest of the section finds a cyclic submodule of a product of copies of
\(B\) in which every nonzero vector has high degree.

\subsection*{Degree functions on right \texorpdfstring{\(B\)}{B}-modules}
A \emph{degree function} on a right \(B\)-module \(M\) assigns an
integer \(\deg v\ge0\) to each nonzero \(v\in M\) so that, with
\(\deg 0=-\infty\) and \(-\infty+1=-\infty\),
\begin{equation}\label{eq:degree}
 \deg(v+v')\le\max\{\deg v,\deg v'\},\qquad
 \deg(vr)\le\deg v,\qquad \deg(vX)=\deg v+1
\end{equation}
for \(v,v'\in M\) and \(r\in R\). A sum of nonzero vectors of distinct
degrees then has the largest of those degrees.

\emph{The main example.}
Let \(Q\) be an ideal of \(R\) with \(P\subseteq QS\), and put
\(F_Q=S/QS\). Since \(QS\) is a right ideal of \(S\), multiplication
on the right makes \(F_Q\) a right \(S\)-module. For every \(f\in S\)
and \(p\in P\) we have \(fp\in P\subseteq QS\). Thus \(t\) and \(t+p\)
act identically on \(F_Q\), so the formula
\[
  (f+QS)(t+P)=ft+QS
\]
defines a right action of \(B=S/P\) on \(F_Q\). In particular,
\(F_Q=u_QB\) with \(u_Q=1+QS\).

\emph{Degree on \(F_Q\).}
Since \(QS\) consists of the polynomials with all coefficients in \(Q\),
reducing coefficients modulo \(Q\) gives the decomposition
\[
 F_Q=\bigoplus_{i\ge0}(R/Q)x^i,\qquad
 v=c_0+c_1x+\cdots+c_dx^d\quad(c_i\in R/Q,\ c_d\ne0)
\]
for a nonzero vector \(v\), where \(x^i\) denotes \(x^i+QS\).
The left action of \(R/Q\) commutes with the right action of \(B\).
The expansion of \(v\) is unique, so we may set \(\deg v=d\).
Addition gives the first inequality in \eqref{eq:degree}. The Ore
relation gives the second, since \(x^ir\) has degree at most \(i\).
Finally, \(vX=\sum_{i=0}^d c_ix^{i+1}\) has degree \(d+1\).

\subsection*{Admissible primes}
A right \(B\)-module is \emph{torsionless} if it embeds in a product
of copies of \(B\). Submodules and products of torsionless modules are
torsionless \cite[Definition~4.64 and Remark~4.65(c), p.~144]{Lam}.
A nonzero torsionless module is faithful. Indeed, if an ideal \(I\) of
\(B\) kills it, then \(bI=0\) for some nonzero \(b\in B\), so \(I=0\) by
primeness. A prime ideal \(Q\) of \(R\) is \emph{admissible} if
\(P\subseteq QS\) and \(F_Q\) is torsionless.

\begin{lemma}[Vectors of least degree]\label{ore:compare}
Let \(M\ne0\) be a torsionless right \(B\)-module with a degree function,
and let \(V\) consist of the nonzero vectors of least degree, together with
zero. Then \(V\) is a right \(R\)-submodule of \(M\), and some nonzero right
\(R\)-submodule \(U\subseteq V\) has admissible annihilator \(H=\ann_RU\).
\end{lemma}
\begin{proof}
By \eqref{eq:degree} and minimality, \(V\) is closed under addition and
under \(R\). Choose \(0\ne U\subseteq V\) with \(H=\ann_R U\) maximal, using
the ascending chain condition on ideals of \(R\). If \(I_1I_2\subseteq H\)
for ideals \(I_1,I_2\) of \(R\) and \(I_1\nsubseteq H\), then \(UI_1\ne0\).
Its annihilator contains \(H\) and \(I_2\), so \(I_2\subseteq H\). Thus \(H\)
is prime.

For \(f=\sum_i r_ix^i\in S\) and \(u\in U\), we claim that
\[
 u\bar f=0\iff ur_i=0\quad\text{for every }i.
\]
Indeed, let \(d\) be the least degree of a nonzero vector in \(M\).
Since \(ur_i\in U\subseteq V\), whenever \(ur_i\ne0\) we have
\(\deg((ur_i)X^i)=d+i\). Thus the nonzero summands of
\(u\bar f=\sum_i(ur_i)X^i\) have distinct degrees, so the sum
vanishes exactly when every \(ur_i\) vanishes.

Applying this to every \(u\in U\) gives
\(U\bar f=0\iff r_i\in H\text{ for every }i\iff f\in HS\).
In particular, \(P\subseteq HS\), since \(\bar f=0\) for \(f\in P\).

The right \(S\)-linear map \(S\to\prod_{u\in U}M\),
\(f\mapsto(u\bar f)_{u\in U}\), therefore has kernel \(HS\).
It induces a right \(B\)-linear injection \(F_H=S/HS\hookrightarrow
\prod_{u\in U}M\). Since products and submodules of torsionless modules
are torsionless, \(F_H\) is torsionless and \(H\) is admissible.
\end{proof}

\subsection*{Low degrees in \texorpdfstring{\(B\)}{B}}
It remains to find one admissible prime. For \(i\ge0\) let
\(B_i=\sum_{j=0}^i AX^j\) be the image in \(B\) of the polynomials of
degree at most \(i\). The degree of a nonzero element of \(B\) is the
least \(i\) for which it belongs to \(B_i\), and \(\deg 0=-\infty\).
Clearly
\(B_iB_j\subseteq B_{i+j}\), and equality holds since
\(B_{i+j}=B_j+B_iX^j\).

The left ideals \(\{a\in A:aX^i\in B_{i-1}\}\), \(i\ge1\), increase with
\(i\), so they stabilize. Beyond that point, \(aX^{i+1}\in B_i\) implies
\(aX^i\in B_{i-1}\). We can therefore fix \(s\ge0\) such that
\begin{equation}\label{ore:cancel}
 \deg(bX)=\deg b+1\qquad(b\in B,\ \deg b>s).
\end{equation}

We regard degrees at most \(s\) as low. The next lemma concerns the
elements of \(J\) that take \(B_{s+1}\) into low degrees.

\begin{lemma}[Lowering one degree]\label{low}
The set \(U=\{u\in J:B_{s+1}u\subseteq B_s\}\) is nilpotent.
In particular, \(dU=0\) for some nonzero \(d\in B\).
\end{lemma}
\begin{proof}
Multiplying \(B_{s+1}U\subseteq B_s\) by \(B_{i-s-1}\) on the left gives
\(B_iU\subseteq B_{i-1}\) for all \(i>s\). Since \(1\in B_{s+1}\), we have
\(U\subseteq B_s\). Moreover \(AU\), \(UA\) and \(UU\) are contained in \(U\).
Hence \(D=A+U\) is a subring of \(B\) contained in \(B_s\), and \(U\) is an
ideal of \(D\).

As a submodule of the Noetherian left \(A\)-module \(B_s\), the ring
\(D\) is finite over \(A\) on the left, and it is left Noetherian. By the
finite-extension theorem \cite[Proposition~9.1.3(ii), p.~342]{MR}
(or \cite[Theorem~1]{CS}), applied to \(A^{\op}\subseteq D^{\op}\), it is
Jacobson. Thus \(\Jac(D)\) is the prime radical of \(D\), which is
nilpotent. It remains to show that \(U\subseteq\Jac(D)\).

Let \(u\in U\) and put \(g=(1-u)^{-1}\in B\). For \(y\in B_{s+1}\) we have
\(yg=y+(yg)u\). If \(yg\) had degree \(i>s+1\), the right side would lie in
\(B_{i-1}\), a contradiction. Thus \(B_{s+1}g\subseteq B_{s+1}\) and
\(B_{s+1}gu\subseteq B_s\), so \(gu\in U\) and \(g=1+gu\in D\). Hence
\(1-u\) is a unit of \(D\) for every \(u\) in the ideal \(U\), and
\(U\subseteq\Jac(D)\).

For the last claim take \(d=1\) if \(U=0\), and otherwise a nonzero
element \(d\) of the last nonzero power of \(U\).
\end{proof}

\begin{lemma}[Avoiding low degrees]\label{ore:high}
There is a nonzero \(z\in J\) such that for every \(b\in B\)
\[
 B_{s+1}zAb\subseteq B_s\quad\Longrightarrow\quad zAb=0 .
\]
\end{lemma}
\begin{proof}
For \(z\in J\) put \(N_z=\{b\in B:zAb=0\}\). This is a right ideal of \(B\)
stable under left multiplication by \(A\). Thus it is a submodule of \(B\)
over the polynomial ring \(A[T]\), where \(T\) acts as right
multiplication by \(X\). By Irving's observation
\cite[Proposition~2.1]{IrvingII}, \(B\) is Noetherian as a left
\(A[T]\)-module. Indeed, it is cyclic over the left Noetherian ring
\(A[T]\) \cite[Theorem~1.2.9(iv)]{MR}. Choose
\(0\ne z\in J\) with \(N_z\) maximal. Since \(N_z\subseteq N_{pz}\) for
\(p\in B\), we have \(N_{pz}=N_z\) whenever \(pz\ne0\).

Take \(d\) from Lemma~\ref{low}. By primeness \(dpz\ne0\) for some
\(p\in B\), and then \(N_{pz}=N_z=N_{dpz}\). Replacing \(z\) by \(pz\), we
may assume that \(dz\ne0\) and \(N_{dz}=N_z\). If
\(B_{s+1}zAb\subseteq B_s\), then \(zAb\subseteq U\), so \(dzAb=0\). Thus
\(b\in N_{dz}=N_z\), that is, \(zAb=0\).
\end{proof}

\begin{corollary}[Existence]\label{ore:exists}
There exists an admissible prime.
\end{corollary}
\begin{proof}
Recall that \(s\) was fixed in \eqref{ore:cancel} so that
\(\deg(bX)=\deg b+1\) whenever \(\deg b>s\).
Take \(z\) from Lemma~\ref{ore:high}, and put \(N=\{b\in B:zAb=0\}\) and
\(Y=B_{s+1}zA\). For \(b\in B\) we have \(Yb=0\) if and only if \(b\in N\).
Hence \(b+N\mapsto(yb)_{y\in Y}\) embeds \(M=B/N\) in a product of copies of
\(B\). Moreover \(M\ne0\), since \(z\ne0\). We claim that
\[
 \deg(b+N)=\max\{\deg(yb):y\in Y\}
\]
is a degree function on \(M\). The maximum exists since \(Y\subseteq B_e\)
for some \(e\), so \(Yb\subseteq B_{e+j}\) for \(b\in B_j\). The first two
conditions in \eqref{eq:degree} are clear. If \(b\notin N\), then
\(Yb\nsubseteq B_s\) by Lemma~\ref{ore:high}. Thus the maximum exceeds
\(s\), and multiplication by \(X\) raises it by one by \eqref{ore:cancel}.
Apply Lemma~\ref{ore:compare} to \(M\).
\end{proof}

\section{A directed graph on admissible primes}\label{sec:rank}

\noindent\textbf{Plan for Sections~\ref{sec:rank} and~\ref{sec:a-conclusion}.}
We draw arrows labelled by elements of \(J\) between admissible primes
and rule out directed cycles (Lemma~\ref{ore:cycles}).
Among admissible primes of least Goldie rank, we can always follow
another arrow (Lemma~\ref{ore:arrow}).
Section~\ref{sec:a-conclusion} gives a starting prime from which only
finitely many primes are reachable, forcing a cycle and thus contradicting
our assumption that \(J\ne0\).

\subsection*{Arrows}
Let \(Q\) be an admissible prime. To compute the \emph{degree of \(b\)
modulo \(Q\)}, write \(b=\bar f\) with \(f=\sum_i r_ix^i\in S\) and set
\[
 \deg_Q b:=\deg(u_Qb)=\max\{i:r_i\notin Q\},
 \qquad \max\varnothing=-\infty.
\]
This is independent of the choice of \(f\), since \(P\subseteq QS\).

To see why two primes enter the definition of an arrow, consider what
left multiplication by \(x^a\) does to a single term \(rx^i\). By the Ore relation,
\begin{equation}\label{eq:move}
 x^ar=\sigma^a(r)x^a+\text{terms of degree less than }a
 \qquad(r\in R).
\end{equation}
Thus the coefficient of \(x^{a+i}\) in \(x^a(rx^i)\) survives modulo \(Q\)
exactly when \(r\notin H\), where \(H=\sigma^{-a}(Q)\).
This explains why we measure the degree before multiplication modulo \(H\)
and afterwards modulo \(Q\).

The monoid \(\mathbb N_0\) acts on all ideals of \(R\) by
\(n\cdot Q=\sigma^{-n}(Q)\). This action preserves inclusions.
An inverse image of a prime ideal need not be prime, and even when it
is prime we must still check admissibility. In the graph below we draw
an arrow from \(Q\) to \(a\cdot Q\) only when both are admissible primes
and some \(z\in J\) realizes the degree shift for every \(b\in B\).

\begin{definition}[The graph \(\Gamma\)]\label{def:graph}
The vertices are the admissible primes.
For vertices \(Q,H\), an integer \(a>0\) and \(z\in J\), we draw
\(Q\xrightarrow[a]{z}H\) if \(H=\sigma^{-a}(Q)\) and
\begin{equation}\label{eq:raise}
  \deg_Q(zb)=a+\deg_H b\qquad(b\in B),
\end{equation}
where \(a+(-\infty)=-\infty\). The label is \(z\) and the weight is \(a\).
\end{definition}

Taking \(b=1\) gives \(a=\deg_Q z\), so \((Q,z)\) determines the arrow.
For each arrow, \(u_Hb\mapsto u_Qzb\) embeds \(F_H\) in \(F_QJ\) and
raises degrees by \(a\).

\begin{lemma}[Composition and cycles]\label{ore:cycles}
Labels multiply in path order and weights add, that is,
\[
 Q\xrightarrow[a]{z}H\xrightarrow[a']{z'}Q'
 \quad\Longrightarrow\quad Q\xrightarrow[a+a']{zz'}Q'.
\]
The graph \(\Gamma\) has no directed cycles.
\end{lemma}
\begin{proof}
We have \(zz'\in J\), \(Q'=\sigma^{-a'}(\sigma^{-a}(Q))=\sigma^{-(a+a')}(Q)\)
and, by applying \eqref{eq:raise} twice,
\[
 \deg_Q(zz'b)=a+\deg_H(z'b)=(a+a')+\deg_{Q'}b .
\]

A directed cycle would therefore give a loop
\(Q\xrightarrow[d]{z}Q\) with \(d>0\). Since \(z\in J\), we may take
\(b=(1-z)^{-1}\in B\). Then \(u_Qb\ne0\) because \(b\) is a unit.
By \eqref{eq:raise}, \(\deg_Q(zb)=d+\deg_Q b>\deg_Q b\).
Thus the leading term of \(u_Qzb\) cannot cancel in
\(u_Q=u_Qb-u_Qzb\). This gives
\(0=\deg_Q1=d+\deg_Q b>0\), a contradiction.
\end{proof}

\subsection*{Vectors in \texorpdfstring{\(F_QJ\)}{F\_QJ}}
An arrow from \(Q\) will come from a vector of least degree in \(F_QJ\).
Since \(F_Q=u_QB\) and \(BJ=J\), we have \(F_QJ=u_QJ\). Thus each vector in
\(F_QJ\) has the form \(u_Qz\) with \(z\in J\). The next lemma ensures that
weights are positive. It is the only place in this section where we use that
\(R\) is Jacobson.

\begin{lemma}[Positive degrees]\label{ore:constant}
If \(Q\) is admissible, then \(F_QJ\ne0\) and every nonzero vector in
\(F_QJ\) has positive degree.
\end{lemma}
\begin{proof}
Since \(F_Q\) is faithful and \(J\ne0\), we have \(F_QJ\ne0\).

It remains to show that \(F_QJ\) contains no nonzero constant.
Write \(C=R/Q\) and \(u=u_Q\). Suppose that \(cu\in F_QJ\) for some
\(c\in C\). We will show that \(c\in\Jac(C)\) by proving that
\(1-ca\) has a right inverse in \(C\) for every \(a\in C\).

Fix \(a=r+Q\in C\). Since \(au=u\bar r\) and \(F_QJ\) is a right
\(B\)-module, we have
\[
 (ca)u=c(au)=(cu)\bar r\in F_QJ=uJ.
\]
Thus \((ca)u=uj\) for some \(j\in J\), so \((1-ca)u=u(1-j)\).
Since \(1-j\) is a unit of \(B\), multiplication on the right by
its inverse gives
\[
 (1-ca)\bigl(u(1-j)^{-1}\bigr)=u.
\]

To obtain a right inverse in \(C\), write
\(u(1-j)^{-1}=\sum_{i=0}^n e_i uX^i\) with \(e_i\in C\).
Left multiplication by \(1-ca\) multiplies each coefficient by \(1-ca\).
Comparing constant coefficients in the displayed equality gives
\((1-ca)e_0=1\).

Since \(a\) was arbitrary, the Jacobson radical criterion gives
\(c\in\Jac(C)\). But \(R\) is Jacobson and \(Q\) is prime, so
\(\Jac(C)=0\). Hence \(c=0\).
\end{proof}

\subsection*{Goldie rank and regular coefficients}
To construct an arrow from \(Q\), we seek a nonzero vector of least degree
in \(F_QJ\) whose leading coefficient is \emph{regular} in \(C=R/Q\),
that is, neither a left nor a right zero divisor.
The leading coefficients of all nonzero vectors of least degree in \(F_QJ\),
together with zero, form a left ideal of \(C\). A nonzero left ideal need
not contain a regular element. We use Goldie rank to overcome this difficulty.

The \emph{left Goldie rank} \(\rk C\) of a left Noetherian ring \(C\)
is the largest number of nonzero left ideals whose sum in \(C\) is direct
\cite[2.2.9--2.2.10, pp.~53--54]{MR}. A left ideal is \emph{essential} if it meets
every nonzero left ideal nontrivially. If \(C\) is prime, a left ideal is
essential precisely when it contains a regular element, by Goldie's
theorem \cite{Goldie} (see \cite[Lemma~2.3.4 and Proposition~2.3.5(ii),
pp.~58--59]{MR}).

For prime left Noetherian \(C\), the rank \(\rk C\) is also the
largest index of nilpotency of an element of \(C\)
\cite[Corollary~3.2.7, p.~74]{MR}. Thus if \(\rk C=n\), every
nilpotent \(c\in C\) satisfies \(c^n=0\), and some such \(c\)
satisfies \(c^{n-1}\ne0\). We use the left versions of these results
by passing to opposite rings.

\begin{lemma}[A rank comparison]\label{ore:rank}
Let \(C,D\) be prime left Noetherian rings. Suppose that a left ideal
\(I\) of \(C\), with its natural left action, is a \(C\)-\(D\)-bimodule
faithful on the right. Then \(\rk D\le\rk C\). If equality holds,
\(I\) contains a regular element of \(C\).
\end{lemma}
\begin{proof}
Put \(n=\rk D\). We will construct inside \(I\) a direct sum of \(n\)
nonzero left ideals of \(C\).

By the characterization of Goldie rank recalled above, choose \(d\in D\)
with \(d^n=0\) and \(d^{n-1}\ne0\). Since the right action of \(D\) on
\(I\) is faithful, \(cd^{n-1}\ne0\) for some \(c\in I\).
The left annihilator \(K\) of \(cd^{n-1}\) in \(C\) contains no regular
element, so it is not essential by Goldie's theorem. Choose a nonzero
left ideal \(L\) of \(C\) with \(L\cap K=0\). Thus
\[
  0\ne\ell\in L\quad\Longrightarrow\quad \ell cd^{n-1}\ne0.
\]

For \(0\le i<n\), the map \(\ell\mapsto \ell cd^i\) from \(L\) to \(I\)
is left \(C\)-linear by the bimodule property. Its image \(Lcd^i\)
is a nonzero left ideal of \(C\), since multiplying it on the right by
\(d^{n-1-i}\) gives \(Lcd^{n-1}\ne0\).

To see that the sum of these ideals is direct, suppose that
\[
  \ell_0c+\ell_1cd+\cdots+\ell_{n-1}cd^{n-1}=0,\qquad \ell_i\in L.
\]
If some coefficient is nonzero, let \(j\) be the least index with
\(\ell_j\ne0\). Multiply on the right by \(d^{n-1-j}\).
All terms with \(i<j\) were already zero, and those with \(i>j\)
vanish because \(d^n=0\). This leaves \(\ell_jcd^{n-1}=0\),
contrary to the choice of \(L\). Hence
\[
 Lc\oplus Lcd\oplus\cdots\oplus Lcd^{n-1}\subseteq I\subseteq C,
\]
so \(n\le\rk C\).

Suppose now that \(n=\rk C\). If \(I\) were not essential, some nonzero
left ideal \(L'\) of \(C\) would satisfy \(L'\cap I=0\).
Adjoining \(L'\) to the displayed sum would give a direct sum of
\(n+1\) nonzero left ideals of \(C\), contradicting \(\rk C=n\).
Thus \(I\) is essential and contains a regular element by Goldie's theorem.
\end{proof}

\subsection*{Primes of least Goldie rank}
Let \(m\) be the least value of \(\rk(R/Q)\) among admissible primes
and let \(\Fam\) consist of all admissible \(Q\) with \(\rk(R/Q)=m\).
This family is nonempty by Corollary~\ref{ore:exists}.

\begin{lemma}[Arrows within \(\Fam\)]\label{ore:arrow}
From each \(Q\in\Fam\) there is an arrow to a member of \(\Fam\).
\end{lemma}
\begin{proof}
Fix \(Q\in\Fam\) and put \(C=R/Q\). We first find an admissible prime
\(H\) and then use Lemma~\ref{ore:rank} to show that \(H\in\Fam\)
and to obtain a vector with regular leading coefficient. This vector
will give the arrow from \(Q\) to \(H\).

\emph{Choosing \(H\).}
By Lemma~\ref{ore:constant}, \(F_QJ\ne0\) and the least degree \(a\)
of its nonzero vectors is positive. Put
\[
 V=\{v\in F_QJ:\deg v\le a\}.
\]
Thus every nonzero vector in \(V\) has degree exactly \(a\).
Since \(F_QJ\) is a submodule of the torsionless module \(F_Q\),
it too is torsionless. Applying Lemma~\ref{ore:compare} to \(F_QJ\)
gives a nonzero right \(R\)-submodule \(U\subseteq V\) for which
\(H=\ann_R U\) is an admissible prime.

\emph{The leading coefficient map.}
For \(v=\sum_{i=0}^a c_i u_QX^i\in V\), put \(\lambda(v)=c_a\in C\).
If \(c_a=0\), then \(\deg v<a\), so \(v=0\) by the choice of \(a\).
Thus \(\lambda\) is injective. Left multiplication by \(C\) acts
coefficientwise, so \(V\) is a left \(C\)-module and \(\lambda\)
is left \(C\)-linear.

For \(r\in R\), write \(\alpha(r)=\sigma^a(r)+Q\in C\).
Only the term \(c_a u_QX^a\) can contribute to the coefficient of
\(x^a\) in \(vr\). Hence the Ore relation \eqref{eq:move} gives
\[
 \lambda(vr)=\lambda(v)\alpha(r).
\]

\emph{Constructing the bimodule.}
To apply Lemma~\ref{ore:rank} we need a left ideal of \(C\).
Since \(U\) need not be stable under left multiplication by \(C\),
we take the left ideal \(I=C\lambda(U)\) generated by \(\lambda(U)\).
Give \(I\) the right action \(y\cdot r=y\alpha(r)\).
This preserves \(I\), since for \(b\in C\) and \(u\in U\) we have
\[
 (b\lambda(u))\alpha(r)=b\lambda(ur)\in I.
\]
The two actions commute by associativity in \(C\).
We claim that
\begin{equation}\label{eq:twist}
 r\in H\iff Ur=0\iff \lambda(U)\alpha(r)=0\iff I\alpha(r)=0.
\end{equation}
The first equivalence is the definition of \(H\).
For the second, each \(u\in U\) satisfies \(ur=0\) if and only if
\(\lambda(ur)=0\), since \(\lambda\) is injective. But
\(\lambda(ur)=\lambda(u)\alpha(r)\).
For the last equivalence, if \(\lambda(U)\alpha(r)=0\), then
\(I\alpha(r)=C(\lambda(U)\alpha(r))=0\). The converse follows from
\(\lambda(U)\subseteq I\).

Thus the right action has annihilator \(H\), making \(I\) a
\(C\)-\(R/H\)-bimodule faithful on the right.

\emph{Comparing ranks.}
Since \(H\) is admissible, \(\rk(R/H)\ge m\) by the choice of \(m\).
Lemma~\ref{ore:rank} gives the opposite bound, so
\[
 m\le\rk(R/H)\le\rk C=m.
\]
Hence \(H\in\Fam\). Moreover, the equality case of Lemma~\ref{ore:rank}
gives a regular element \(c\in I\). Since \(\lambda(V)\) is a left
ideal containing \(\lambda(U)\), it contains \(I\). We can therefore
choose \(v\in V\) with \(\lambda(v)=c\).

\emph{Identifying \(H\).}
If \(r\in H\), then \(c\alpha(r)=0\) by \eqref{eq:twist}.
Regularity of \(c\) gives \(\alpha(r)=0\). Conversely, if
\(\alpha(r)=0\), then \(I\alpha(r)=0\), so \(r\in H\). Thus
\[
 H=\ker\alpha=\sigma^{-a}(Q).
\]

\emph{Constructing the arrow.}
Since \(\lambda(vr)=c\alpha(r)\) and \(\lambda\) is injective,
\(vr=0\) exactly when \(r\in H\). Otherwise \(vr\) is a nonzero
vector in \(V\) and has degree \(a\).

Write \(v=u_Qz\) with \(z\in J\), using \(F_QJ=u_QJ\).
For \(b=\sum_i\bar r_iX^i\in B\) we have
\[
 u_Qzb=vb=\sum_i(vr_i)X^i.
\]
The nonzero summands are precisely those with \(r_i\notin H\),
and their degrees \(a+i\) are distinct. Hence
\[
 \deg_Q(zb)=\max_{r_i\notin H}(a+i)=a+\deg_H b,
\]
where both sides are \(-\infty\) if every \(r_i\) lies in \(H\).
This gives the required arrow \(Q\xrightarrow[a]{z}H\).
\end{proof}

\section{A finite orbit and the proof of Theorem~\ref{ore:main}}\label{sec:a-conclusion}

\noindent\textbf{Plan.}
We can keep following arrows in \(\Fam\) by Lemma~\ref{ore:arrow}.
To force a repetition, it suffices to start at a prime \(H\in\Fam\)
with finite orbit, since every arrow leads to an inverse image.
Orbits can be infinite. For example, \(\sigma^{-n}((t))=(t-n)\)
when \(R=\mathbb Q[t]\) and \(\sigma(t)=t+1\).

Our goal is to find \(H\in\Fam\) and \(p>0\) such that
\[
 H\subseteq\sigma^{-p}(H).
\]
Repeated inverse images under \(\sigma^p\) then form an ascending
chain. Once it stabilizes, the orbit repeats. To obtain the inclusion,
we first reduce the choice of \(H\) to a finite list.

\begin{lemma}[A finite list]\label{ore:list}
There is a finite list of primes in \(\Fam\) such that every member
of \(\Fam\) contains a prime on the list.
\end{lemma}

\begin{proof}
More generally, for each subfamily \(\mathcal X\subseteq\Fam\) we seek
a finite list of primes in \(\Fam\) such that each \(Q\in\mathcal X\)
contains one of them. The empty list works if \(\mathcal X\) is empty.
Otherwise put \(I=\bigcap_{Q\in\mathcal X}Q\). By Noetherian induction
we may assume the assertion for all subfamilies whose intersection
strictly contains \(I\).

If \(I\) is not prime, choose ideals \(I_1,I_2\) strictly containing
\(I\) with \(I_1I_2\subseteq I\). Put
\(\mathcal X_j=\{Q\in\mathcal X:I_j\subseteq Q\}\) for \(j=1,2\).
By primeness, \(\mathcal X=\mathcal X_1\cup\mathcal X_2\).
For each nonempty \(\mathcal X_j\) we have
\(\bigcap_{Q\in\mathcal X_j}Q\supseteq I_j\supsetneq I\).
Induction gives a finite list for each subfamily. Combining the
lists proves the assertion.

If \(I\) is prime, it suffices to show that \(I\in\Fam\), since then
\(I\) alone will do. Indeed, \(IS=\bigcap_{Q\in\mathcal X}QS\)
by comparison of coefficients. Thus \(P\subseteq IS\), and \(F_I\)
embeds in \(\prod_{Q\in\mathcal X}F_Q\) by the diagonal map.
Thus \(F_I\) is torsionless, so \(I\) is admissible and \(\rk(R/I)\ge m\).

For the reverse inequality we follow \cite[Proposition~4.6.3, p.~132]{MR}.
Let \(r+I\) be nilpotent. For each \(Q\in\mathcal X\), \(r+Q\) is
nilpotent and \(\rk(R/Q)=m\), so \(r^m\in Q\) by the characterization
of rank in \cite[Corollary~3.2.7, p.~74]{MR}. Hence \(r^m\in I\).
The same characterization applied to \(R/I\) gives \(\rk(R/I)\le m\).
Thus \(I\in\Fam\).
\end{proof}

\begin{proof}[Proof of Theorem~\ref{ore:main}]
\emph{Choosing the starting prime.}
Start with any \(H_0\) on the list from Lemma~\ref{ore:list}.
Given \(H_i\), use Lemma~\ref{ore:arrow} to follow an arrow of weight
\(p_i>0\) to a prime \(\sigma^{-p_i}(H_i)\in\Fam\).
Choose a prime \(H_{i+1}\) on the list contained in this target.
Thus \(H_{i+1}\subseteq\sigma^{-p_i}(H_i)\).

Since the list is finite, \(H_i=H_k\) for some \(i<k\).
Inverse images preserve inclusions, so combining the inclusions
from \(i\) to \(k\) gives
\[
 H_i=H_k\subseteq\sigma^{-(p_i+\cdots+p_{k-1})}(H_i).
\]
Put \(H=H_i\) and \(p=p_i+\cdots+p_{k-1}\). Taking inverse images
under \(\sigma^p\) repeatedly gives the ascending chain
\[
 H\subseteq\sigma^{-p}(H)\subseteq\sigma^{-2p}(H)\subseteq\cdots .
\]
It stabilizes since \(R\) is left Noetherian.
Once \(\sigma^{-np}(H)=\sigma^{-(n+1)p}(H)\), taking further
inverse images gives \(\sigma^{-i}(H)=\sigma^{-(i+p)}(H)\) for every
\(i\ge np\). Hence the orbit of \(H\) is finite.

\emph{Forcing a directed cycle.}
The repetition \(H_i=H_k\) need not give a cycle, since we may have
replaced each target by a smaller prime on the list. We now start
at \(H\) and keep the actual target of each arrow. Put
\[
 \Fam_H=\Fam\cap\{\sigma^{-n}(H):n\ge0\}.
\]
This finite set contains \(H\). From each \(Q=\sigma^{-n}(H)\in\Fam_H\),
Lemma~\ref{ore:arrow} gives an arrow of some weight \(a>0\) to a member
of \(\Fam\). Its target is \(\sigma^{-a}(Q)=\sigma^{-(n+a)}(H)\),
so it also lies in \(\Fam_H\). Following these arrows within
\(\Fam_H\) forces a directed cycle, contradicting Lemma~\ref{ore:cycles}.
\end{proof}

\begin{remark}[The case \(\delta=0\)]\label{rem:reduction}
For \(S=R[x;\sigma]\) with \(R\) left Noetherian and Jacobson,
\cite[Theorem~2.13]{NM} suffices even for noninjective \(\sigma\).
Indeed, put \(K=\bigcup_{n\ge1}\ker\sigma^n\). Since \(\sigma^{-1}(K)=K\),
the induced endomorphism of \(R/K\) is injective, so \(S/KS\) is
Jacobson by that theorem. If a prime ideal \(P\) of \(S\) omits \(x\),
then \(xf\in P\) implies \(f\in P\) since \(xSf\subseteq Sxf\), as in
\cite[proof of Theorem~2.13, p.~242]{NM}. Applying this repeatedly to
\(x^nr=0\) for \(r\in\ker\sigma^n\) gives \(K\subseteq P\).
Thus every prime factor of \(S\) is a prime factor of \(R\) or \(S/KS\).
\end{remark}

\section{Preliminaries for Theorem~\ref{thm:B}}\label{sec:example}
We now take \(\delta=0\) and construct the counterexample. In this
section \(R\) will be right Noetherian and will fail to be left
Noetherian. We first describe the two shifts on which the construction
depends, then give a criterion for finding a prime factor of
\(S=R[x;\sigma]\) with nonzero radical.

\subsection*{The coefficient ring and the two shifts}
\begin{definition}[Bergman's construction {\cite[Example~3.1]{NM}}]\label{def:bergman}
Let \(k\) be a field and \(F=k(s_{ij}\mid i,j\ge0)\) the field of
rational functions in the independent variables \(s_{ij}\).
Define two \(k\)-endomorphisms of \(F\) by
\[
  \alpha(s_{ij})=s_{i+1,j},\qquad \beta(s_{ij})=s_{i,j+1}.
\]
Take \(R=F[y;\beta]^{\op}\). Reversing multiplication in the skew
polynomial ring replaces \(yf=\beta(f)y\) by \(fy=y\beta(f)\).
Thus \(R=\bigoplus_{n\ge0}y^n F\) with coefficients on the right.
Define \(\sigma:R\to R\) by
\[
  \sigma\Bigl(\sum_n y^n f_n\Bigr)=\sum_n y^n\alpha(f_n)
  \qquad(f_n\in F).
\]
\end{definition}

The two shifts have different roles. Moving a variable past \(y\)
raises its second index. In \(S=R[x;\sigma]\), moving \(x\) past a variable
raises its first index. For example,
\[
  s_{00}y=ys_{01},\qquad xs_{00}=s_{10}x,\qquad xy=yx .
\]

\begin{lemma}[Properties of \(R\), \(\sigma\) and \(S\)]\label{lem:bergman}
The ring \(R\) is a Jacobson right principal ideal domain and fails
to be left Noetherian. The endomorphism \(\sigma\) is injective and
is not surjective. The ring \(S=R[x;\sigma]\) is neither left nor
right Noetherian.
\end{lemma}

\begin{proof}
\emph{Principal right ideals.}
The rule \(fy=y\beta(f)\) gives
\((y^n f)(y^p g)=y^{n+p}\beta^p(f)g\). Since \(\beta\) is injective,
degrees add in nonzero products, so \(R\) is a domain.
For right division, suppose \(q,h\) have leading terms \(y^n c\) and
\(y^{n+d}b\), respectively, with \(d\ge0\). The leading term of
\(qy^d u\) is \(y^{n+d}\beta^d(c)u\). Taking
\(u=\beta^d(c)^{-1}b\) therefore cancels the top term of \(h\) in
\(h-qy^du\). Repetition gives \(h=qs+r\) with \(r=0\) or
\(\deg_y r<n\). If \(q\) has least degree among the nonzero elements
of a right ideal \(L\) and \(h\in L\), then \(r=h-qs\in L\) forces
\(r=0\). Thus \(L=qR\).

\emph{The Jacobson property.}
For a nonzero prime ideal \(L\), choose \(0\ne q\in L\) of degree \(d\).
By division the images of \(1,y,\ldots,y^{d-1}\) span \(R/L\) over \(F\)
on the right. Thus \(R/L\) is prime right Artinian, hence simple Artinian.
For the zero prime, \(0\ne q\in\Jac(R)\) would make \(1-qy\) a unit
of positive degree, which is impossible since degrees add.
Thus \(R\) is Jacobson.

\emph{Failure of left Noetherianity.}
The left ideals \(Ry s_{00}^j\), \(j\ge0\), form an infinite direct
sum. Indeed, the right coefficients in \(Rys_{00}^j\) lie in
\(\beta(F)s_{00}^j\), and the powers of \(s_{00}\) are linearly
independent over \(\beta(F)=k(s_{ij}\mid i\ge0,\ j\ge1)\).

\emph{The endomorphism \(\sigma\).}
The product formula and \(\alpha\beta=\beta\alpha\) show that
\(\sigma\) preserves multiplication. It is injective because
\(\alpha\) is, and its image omits \(s_{00}\).

\emph{The two sides of \(S\).}
Setting \(x=0\) gives the quotient \(R\), so \(S\) cannot be left
Noetherian. Setting \(y=0\) gives \(\bar S=F[x;\alpha]\), since
\(\sigma\) fixes \(y\) and restricts to \(\alpha\) on \(F\).
In \(\bar S\) the right ideals \(s_{00}^j x\bar S\), \(j\ge0\), form an
infinite direct sum. Indeed,
\[
  s_{00}^j x \sum_i f_i x^i
       =\sum_i s_{00}^j\alpha(f_i)x^{i+1},
\]
and the powers of \(s_{00}\) are linearly independent over
\(\alpha(F)=k(s_{ij}\mid i\ge1,\ j\ge0)\). Hence neither \(\bar S\)
nor \(S\) is right Noetherian.
\end{proof}

\subsection*{Choosing the prime ideal}
We will impose relations that make the ideal generated by a chosen
element \(a\) locally nilpotent, meaning that for each finite subset all
sufficiently long products of its elements vanish. We must also ensure that \(a\) survives
in some prime factor. The following lemma separates these two tasks.

\goodbreak
\begin{lemma}[A prime factor with nonzero radical]\label{lem:prime-test}
Let \(T\) be a unital ring, \(\mathcal I\) a two-sided ideal of \(T\),
and \(a\in T\). Assume the following.\nopagebreak[4]
\begin{enumerate}
\item[(a)] For each finite subset \(\mathcal B\subseteq T\) there is an \(r\ge2\)
such that \((ab_1)\cdots(ab_r)\in\mathcal I\) whenever
\(b_1,\ldots,b_r\in \mathcal B\).
\item[(b)] There are sequences \((w_h)\) and \((t_h)\) in \(T\) with \(w_0=a\),
\(w_{h+1}=w_ht_hw_h\) and \(w_h\notin \mathcal I\) for all \(h\ge0\).
\end{enumerate}
Then some prime ideal \(P\supseteq\mathcal I\) has the property that
\(a+P\) generates a nonzero locally nilpotent two-sided ideal of
\(T/P\), contained in \(\Jac(T/P)\).
\end{lemma}

\begin{proof}
\emph{Choosing a prime that omits \(a\).}
By (b), \(\mathcal I\) is disjoint from \(\{w_h:h\ge0\}\).
Choose a two-sided ideal \(P\) maximal among those containing
\(\mathcal I\) and disjoint from this set. Such a \(P\) exists by
Zorn's lemma, since unions of nonempty chains preserve both properties.
In particular \(a=w_0\notin P\).

Let \(L_1,L_2\) be two-sided ideals of \(T\) with neither contained
in \(P\). By maximality, \(P+L_1\) and \(P+L_2\) each contain some
\(w_i\), hence all subsequent terms by the recurrence. For a common
index \(h\) we therefore have
\[
  w_{h+1}=w_ht_hw_h\in(P+L_1)(P+L_2)\subseteq P+L_1L_2.
\]
Since \(w_{h+1}\notin P\), we have \(L_1L_2\not\subseteq P\).
Thus \(P\) is prime.

\emph{Local nilpotence.}
Represent a finite subset of the ideal generated by \(a+P\) using finite sums of terms
\(paq\). Apply (a) to the finite set of all \(q\) and all \(qp'\)
from this list. Every product of \(r\) terms then has the form
\[
  p_1(aq_1p_2)\cdots(aq_{r-1}p_r)(aq_r)\in\mathcal I.
\]
Thus all products of length \(r\) from the given subset vanish in
\(T/P\). For every \(z\) in this ideal and every \(s\in T/P\), the
element \(sz\) is in the ideal and is nilpotent. Thus \(1-sz\) is
invertible by a finite geometric sum. The Jacobson radical
criterion gives the containment in \(\Jac(T/P)\).
\end{proof}

\section{Nilpotence relations and gaps in words}\label{sec:b-words}

We apply Lemma~\ref{lem:prime-test} to \(S=R[x;\sigma]\) with
\(a=ys_{00}x\). The prime used by Bergman in \cite[Example~3.1]{NM} contains
\(a\), so we need a different prime. We choose the relations to
satisfy part~(a) and use the words of Smoktunowicz and Vishne
\cite[p.~512]{SV} for part~(b). Their construction develops an example of Zelmanov \cite{Z}.

Since \(xr=\sigma(r)x\), the \(x\)-degree gives a grading
\begin{equation}\label{eq:x-grading}
 S=\bigoplus_{i\ge0}Rx^i,\qquad (Rx^i)(Rx^j)\subseteq Rx^{i+j}.
\end{equation}

\begin{definition}[Nilpotence relations and words]\label{def:relations}
Let \(\mathcal I\) be the two-sided ideal of \(S\) generated by
\[
   \{(ab_1)\cdots(ab_r): r\ge2,\quad b_1,\ldots,b_r\in S_{r-1}\},
\]
where \(S_{r-1}=\bigoplus_{m<r}Rx^m\) consists of the polynomials
of \(x\)-degree less than \(r\), including zero.
Let \(\mathsf{A},\mathsf{X}\) be formal letters. We evaluate words by the \(k\)-algebra map
\[
 \varepsilon:k\langle \mathsf{A},\mathsf{X}\rangle\longrightarrow S,\qquad
 \mathsf{A}\longmapsto a,\quad \mathsf{X}\longmapsto x.
\]
Define the words \(W_h\) and their values \(w_h\in S\) by
\[
 W_0=\mathsf{A},\qquad W_{h+1}=W_h \mathsf{X}^{2^{h+1}}W_h,\qquad
 w_h=\varepsilon(W_h)\quad(h\ge0).
\]
\end{definition}

We take \(t_n=2^n\) in the recurrence of \cite[p.~512]{SV}, so
\(W_h\) corresponds to \(v_{h+1}\).
Every finite subset of \(S\) lies in \(S_{r-1}\) for some \(r\ge2\),
so the defining relations give Lemma~\ref{lem:prime-test}(a).
Since \(w_0=a\) and \(w_{h+1}=w_hx^{2^{h+1}}w_h\), part~(b) reduces
to showing that \(w_h\notin\mathcal I\) for every \(h\).

For \(r=2\) and \(b_1=b_2=1\) we get \(a^2\in\mathcal I\), hence
\(a^2x^2\in\mathcal I\). What distinguishes \(w_1=ax^2a\) is the
position of the second \(\mathsf{A}\). Number positions from \(0\), let
\(\Lambda(W)\) record the positions of \(\mathsf{A}\) in \(W\), and put
\(\Lambda_h=\Lambda(W_h)\).
\[
\begin{array}{c|c|c}
  W & \Lambda(W) & \varepsilon(W)\text{ in }S \\ \hline
  \mathsf{A}^2\mathsf{X}^2 & \{0,1\} & a^2x^2\\
  W_1=\mathsf{A}\mathsf{X}^2\mathsf{A} & \{0,3\} & w_1=ax^2a\\
  W_2=\mathsf{A}\mathsf{X}^2\mathsf{A}\mathsf{X}^4\mathsf{A}\mathsf{X}^2\mathsf{A} & \{0,3,8,11\} & w_2=ax^2ax^4ax^2a
\end{array}
\]
To relate positions in \(W\) to its value in \(S\), define for \(i\ge0\) the right ideal
\[
 \mathcal M_i=Rx^i aS
    =\left\{\sum_{\nu=1}^m p_\nu a q_\nu:
      p_\nu\in Rx^i,\ q_\nu\in S,\ m\ge0\right\}.
\]
If \(i\in\Lambda(W)\), write \(W=U\mathsf{A}V\) with \(U\) of length \(i\).
Since \(a,x\in Rx\), we have \(\varepsilon(U)\in Rx^i\) by
\eqref{eq:x-grading}. Thus \(\varepsilon(W)=\varepsilon(U)a\varepsilon(V)\in \mathcal M_i\).
For example \(a^2x^2\in \mathcal M_1\). To show \(ax^2a\notin \mathcal M_1\) we must
exclude every expression of \(ax^2a\) as a sum of such products.

We will prove
\begin{equation}\label{eq:two-inclusions}
 \mathcal I\subseteq\sum_{i\notin\Lambda_h}\mathcal M_i,
 \qquad
 w_h\notin\sum_{i\notin\Lambda_h}\mathcal M_i .
\end{equation}
We prove the first assertion here. After expanding each \(b_\nu\)
into homogeneous parts, the \(x\)-degrees preceding successive factors
\(a\) differ by at most \(r\). The next lemma shows why these degrees
cannot all lie in \(\Lambda_h\). Section~\ref{sec:b-conclusion} proves
the second assertion by examining coefficients.

\begin{lemma}[Gaps in \(\Lambda_h\)]\label{lem:word-gaps}
Let \(r\ge2\). If \(i_1<\cdots<i_r\) belong to \(\Lambda_h\), then
\(i_{\nu+1}-i_\nu>r\) for some \(1\le\nu<r\).
\end{lemma}

\begin{proof}
The word \(W_h\) contains \(2^h\) letters \(\mathsf{A}\), since each step
doubles their number. We induct on \(h\). For \(h=0\) there is only
one index. For \(h\ge1\) write
\[
 W_h=W_{h-1}\,\mathsf{X}^{2^h}\,W_{h-1}.
\]
If all the chosen indices are in one copy of \(W_{h-1}\), the result
follows by induction, since translating indices preserves gaps.
Otherwise the last chosen index in the first copy and the first
chosen index in the second are consecutive in our list. The \(2^h\)
intervening letters \(\mathsf{X}\) give a gap of at least \(2^h+1\), which
exceeds \(r\) because \(r\le 2^h\). This explains the choice of the
exponent \(2^h\) in the middle block.
\end{proof}

\begin{lemma}[Location of the relations]\label{lem:relations-location}
For every \(h\ge0\), \(\mathcal I\subseteq\sum_{i\notin\Lambda_h} \mathcal M_i\).
\end{lemma}

\begin{proof}
Fix \(h\). Consider a multiple \(u(ab_1)\cdots(ab_r)v\) of a
defining relation. Expand \(u\) and each \(b_\nu\) into homogeneous
parts. It suffices to treat one summand
\[
 z=u_p(ac_1)\cdots(ac_r)v,\qquad
 u_p\in Rx^p,\quad c_\nu\in Rx^{m_\nu},\quad 0\le m_\nu<r,
\]
where \(c_\nu\) is the degree-\(m_\nu\) part of \(b_\nu\).
For instance, \(z\in\mathcal M_p\) and \(z\in\mathcal M_{p+1+m_1}\)
since \(u_pac_1\in Rx^{p+1+m_1}\). In general put
\[
 i_1=p,\qquad i_{\nu+1}=i_\nu+1+m_\nu\quad(1\le\nu<r).
\]
By \eqref{eq:x-grading} the product \(u_p(ac_1)\cdots(ac_{\nu-1})\)
belongs to \(Rx^{i_\nu}\). The next factor is \(a\), so \(z\in \mathcal M_{i_\nu}\).

Now \(1\le i_{\nu+1}-i_\nu\le r\). By Lemma~\ref{lem:word-gaps},
the \(r\) distinct indices cannot all lie in \(\Lambda_h\).
Hence \(z\in \mathcal M_i\) for some \(i\notin\Lambda_h\). Summing proves the inclusion.
\end{proof}

\section{Conclusion of the proof of Theorem~\ref{thm:B}}\label{sec:b-conclusion}

\emph{Plan.} Fix \(h\ge0\). By Lemma~\ref{lem:relations-location},
it remains to show that \(w_h\) lies outside \(\sum_{i\notin\Lambda_h}\mathcal M_i\).
The two shifts record the positions of the letters \(\mathsf{A}\) in a
coefficient of \(w_h\). We will construct a linear map that vanishes
on this sum but takes a nonzero value on \(w_h\).

Write \([z]_{n,m}=f_{nm}\) in the unique expansion
\(z=\sum_{n,m\ge0}y^n f_{nm}x^m\) with \(f_{nm}\in F\).
The two shifts give
\begin{equation}\label{eq:term-product}
 (y^n f x^i)(y^p g x^m)=y^{n+p}\beta^p(f)\alpha^i(g)x^{i+m}.
\end{equation}
For the values of \(\mathsf{A}^2\mathsf{X}^2\) and \(\mathsf{A}\mathsf{X}^2\mathsf{A}\), respectively, this gives
\[
 [a^2x^2]_{2,4}=s_{01}s_{10},\qquad [ax^2a]_{2,4}=s_{01}s_{30}.
\]
The first indices record the positions of \(\mathsf{A}\) in the word.

\goodbreak
\begin{lemma}[The coefficient in one bidegree]\label{lem:one-copy}
Fix \(N,d\ge1\).\nopagebreak[4]
\begin{enumerate}
\item[(a)] If \(W\) is a word of length \(d\) with \(N\) occurrences of \(\mathsf{A}\)
at positions \(i_1<\cdots<i_N\), then
\[
 [\varepsilon(W)]_{N,d}=\prod_{\nu=1}^N s_{i_\nu,N-\nu}\ne0.
\]
\item[(b)] If \(z\in \mathcal M_i\), then \([z]_{N,d}=0\) for \(i\ge d\).
For \(i<d\), this coefficient is a finite sum of terms
\(s_{ij}c\), where \(0\le j<N\) and \(c\) is a rational function
of the variables other than \(s_{ij}\).
\end{enumerate}
\end{lemma}

\begin{proof}
(a) Evaluate \(W\) from left to right. At the \(\nu\)-th \(\mathsf{A}\)
the preceding product has \(x\)-degree \(i_\nu\), so multiplication
by \(a=ys_{00}x\) introduces \(\alpha^{i_\nu}(s_{00})=s_{i_\nu,0}\).
Each later \(\mathsf{A}\) raises the second index by one and each \(\mathsf{X}\) leaves
it unchanged. The final index is therefore \(N-\nu\).

(b) It suffices by additivity to consider \((y^n f x^i)a(y^j g x^m)\).
Applying \eqref{eq:term-product} twice gives
\[
 (y^n f x^i)a(y^j g x^m)
 = y^{n+1+j}\,\beta^{j+1}(f)\,s_{ij}\,\alpha^{i+1}(g)\,x^{i+1+m}.
\]
This contributes to \([z]_{N,d}\) only if \(n+1+j=N\) and \(i+1+m=d\),
so \(j<N\) and \(i<d\). Every variable in \(\beta^{j+1}(f)\) has
second index greater than \(j\), and every variable in
\(\alpha^{i+1}(g)\) has first index greater than \(i\).
Thus neither factor involves \(s_{ij}\), even in its denominator.
\end{proof}

We want a linear map that kills \(s_{01}s_{10}\) and fixes \(s_{01}s_{30}\).
We say that a rational function \emph{omits} a set of variables if it
belongs to the subfield generated over \(k\) by the remaining variables.

\begin{lemma}[Separation of coefficients]\label{lem:coefficient-separation}
Let \(\mathcal V\) be a finite set of variables \(s_{ij}\). There is a
\(k\)-linear map \(\Psi_{\mathcal V}:F\to F\) with these properties.
\begin{enumerate}
\item[(a)] \(\Psi_{\mathcal V}(f)=f\) if \(f\) omits \(\mathcal V\).
\item[(b)] \(\Psi_{\mathcal V}(tc)=0\) if \(t\in \mathcal V\) and \(c\) omits \(t\).
\end{enumerate}
\end{lemma}

\begin{proof}
For one variable use \(\Psi_t(f)=f-t\,\partial f/\partial t\).
If \(c\) omits \(t\), then \(\Psi_t(c)=c\) and \(\Psi_t(tc)=tc-tc=0\) in
every characteristic. The \(\Psi_t\) commute since distinct partial
derivatives commute and each kills the other variable. Set
\(\Psi_{\mathcal V}=\prod_{t\in \mathcal V}\Psi_t\), taking \(\Psi_\varnothing\) to be the identity.
In (a) every factor fixes \(f\). In (b) apply \(\Psi_t\) first.
\end{proof}

For \(W_1=\mathsf{A}\mathsf{X}^2\mathsf{A}\) we have \(\Lambda_1=\{0,3\}\). Take
\(\mathcal V=\{s_{10},s_{11},s_{20},s_{21}\}\). Then \(\Psi_{\mathcal V}\) fixes
\([w_1]_{2,4}\) and kills \([z]_{2,4}\) for \(z\in \mathcal M_1+\mathcal M_2\) by
Lemma~\ref{lem:one-copy}(b). Thus \(w_1\notin \mathcal M_1+\mathcal M_2\).

\begin{lemma}[Membership in a sum of the \(\mathcal M_i\)]\label{lem:words-survive}
If \(\Omega\subseteq\Z_{\ge0}\) and \(W\) contains \(\mathsf{A}\), then
\[
 \varepsilon(W)\in\sum_{i\in \Omega}\mathcal M_i
 \quad\Longleftrightarrow\quad \Omega\cap\Lambda(W)\ne\varnothing.
\]
In particular, \(w_h\notin\mathcal I\) for every \(h\ge0\).
\end{lemma}

\begin{proof}
If \(i\in\Omega\cap\Lambda(W)\), then \(\varepsilon(W)\in\mathcal M_i\)
as shown in Section~\ref{sec:b-words}.

Suppose \(\Omega\cap\Lambda(W)=\varnothing\). Let \(d\) be the length
of \(W\) and \(N\) the number of occurrences of \(\mathsf{A}\). Set
\[
 \mathcal V=\{s_{ij}:i\in \Omega,\ i<d,\ 0\le j<N\},\qquad
 \Phi(z)=\Psi_{\mathcal V}\bigl([z]_{N,d}\bigr).
\]
By Lemma~\ref{lem:one-copy}(a), \([\varepsilon(W)]_{N,d}\)
omits \(\mathcal V\), so \(\Phi(\varepsilon(W))=[\varepsilon(W)]_{N,d}\ne0\).
For \(i\in \Omega\) and \(z\in \mathcal M_i\), Lemma~\ref{lem:one-copy}(b) expresses
\([z]_{N,d}\) as a sum of terms \(s_{ij}c\) with \(s_{ij}\in \mathcal V\) and
\(c\) omitting \(s_{ij}\). Each is killed by \(\Psi_{\mathcal V}\), so \(\Phi\)
vanishes on \(\sum_{i\in \Omega}\mathcal M_i\) by linearity.

For \(W=W_h\), take \(\Omega\) to be the complement of \(\Lambda_h\).
Then \(w_h\notin\sum_{i\in \Omega}\mathcal M_i\), while Lemma~\ref{lem:relations-location}
puts \(\mathcal I\) inside this sum. This proves \eqref{eq:two-inclusions}
and gives \(w_h\notin\mathcal I\).
\end{proof}

\begin{proof}[Proof of Theorem~\ref{thm:B}]
Lemma~\ref{lem:bergman} gives the required properties of \(R\)
and \(\sigma\). Definition~\ref{def:relations} and
Lemma~\ref{lem:words-survive} verify (a) and (b) of
Lemma~\ref{lem:prime-test}. Thus for some prime \(P\) of \(S\),
\(a+P\) generates a nonzero locally nilpotent ideal in \(\Jac(S/P)\).
Hence \(S\) is not Jacobson.
\end{proof}

\goodbreak
\begin{remark}[The prime factor]\label{rem:example}
(a) Since \(R\) is a domain and \(\sigma\) is injective, \(x\)-degrees
add in nonzero products. Thus \(1-fx\) cannot be a unit for \(0\ne f\in S\),
so \(\Jac(S)=0\). For radicals of skew polynomial rings see \cite{KNZ}.

(b) Neither \(x\) nor \(y\) lies in \(P\), since \(a=ys_{00}x\notin P\).
Put \(u=ays_{00}\). Then \(ux=a^2\in\mathcal I\subseteq P\), but
\(u\notin P\). Indeed \(s_{00}\) is a unit and \(Sy\subseteq yS\), so
\(u\in P\) would give \(aSy\subseteq P\), contrary to primeness.
Thus \(x\) is a zero divisor modulo \(P\), with the witness \(u+P\)
in \(\Jac(S/P)\). For left Noetherian \(R\) this is impossible
\cite[proof of Theorem~2.13]{NM}.

(c) \(S/P\) fails the ascending chain condition on annihilators on
both sides, so it is neither left nor right Goldie. Indeed, write
\(T=S/P\) and let \(I\) be the nonzero nil ideal generated by \(a+P\).
If right annihilators satisfied this condition, choose \(0\ne h\in I\)
with maximal right annihilator among such elements. By primeness
there is \(t\in T\) with \(hth\ne0\). The right annihilators of
\(h\) and \(hth\) are therefore equal. Thus left multiplication by
\(ht\) is injective on \(hT\), which is impossible since \(ht\in I\)
is nilpotent. Apply the same argument to the opposite ring.
\end{remark}

\subsection*{Use of AI}
The author used AI tools, including Codex (OpenAI) and Claude
(Anthropic), to develop and check the proofs and to draft and revise
the manuscript. The author takes full responsibility for its contents.

\end{document}